\documentclass[final,3p,nopreprintline]{elsarticle}
\usepackage{lmodern}
\usepackage{eurosym}
\usepackage{amsfonts}
\usepackage{amsmath}
\usepackage{amssymb}
\usepackage{graphicx}
\usepackage[tableposition=top]{caption}
\usepackage{subcaption}
\usepackage{float}
\usepackage{color}
\usepackage{setspace}
\usepackage{placeins}
\usepackage{mathrsfs}
\usepackage{enumitem}
\usepackage{empheq}
\usepackage[utf8]{inputenc}\emergencystretch=2em
\newsavebox \foobox
\newlength{\foodim}

\newtheorem{theorem}{Theorem}
\newproof{proof}{Proof}

\newtheorem{corollary}{Corollary}

\newtheorem{proposition}{Proposition}
\newtheorem{remark}{Remark}

\numberwithin{equation}{section}

\begin{document}

\begin{frontmatter}
\title{Global existence of coupled reaction-diffusion systems with polynomial growth on evolving domains}
\author{Redouane Douaifia$^{a,*}$, Salem Abdelmalek$^{b}$, Mokhtar Kirane$^{c}$}
\address{(a) National Higher School of Telecommunications and Information and Communication Technologies - Abdelhafid Boussouf, Oran, Algeria
\\
(b) Department of Mathematics, Laboratory (LAMIS), Echahid Cheikh Larbi Tebessi University, Tebessa, Algeria
\\
(c) Department of Mathematics, College of Computing and Mathematical Sciences, Khalifa University, P.O. Box: 127788, Abu
Dhabi, UAE
\\
(*) Corresponding author, email: redouane.douaifia@ensttic.dz
}
\begin{abstract}
This paper examines the global existence and uniqueness of solutions for a class of weakly coupled reaction-diffusion systems with polynomial growth, posed on spatial domains that evolve isotropically over time. The nonlinearities are quasi-positive and satisfy a mass control condition together with one weighted mass control condition, whose weight meets an explicit threshold depending on the diffusion coefficients, the space dimension and the growth exponent. Building on S. Kouachi's work on fixed domains, we employ a Lyapunov functional to extend classical global existence results to evolving domains with an arbitrary positive scale factor of class $C^{2}$. If both conditions hold with zero constants, we also show that the solutions are bounded uniformly in time, provided that the scale factor is bounded above and away from zero and has a bounded derivative. Numerical simulations of Turing spots on a growing disk illustrate the global existence result.
\end{abstract}
\end{frontmatter}

\section{Introduction}
In this paper, we investigate a class of reaction-diffusion systems on an evolving spatial domain, which can be expressed as follows:

\begin{equation}
\left\{ 
\begin{array}{ll}
\displaystyle\frac{\partial u}{\partial t}+\nabla \cdot\left( \vartheta u\right) -d_{1}\Delta
u =f\left( u,v\right) & \text{in }\Omega _{t}\times \left( 0,T\right)
,\smallskip \\ 
\displaystyle\frac{\partial v}{\partial t}+\nabla \cdot\left( \vartheta v\right) -d_{2}\Delta
v =g\left( u,v\right) & \text{in }\Omega _{t}\times \left( 0,T\right)
,\smallskip \\ 
\displaystyle\frac{\partial u}{\partial \nu }\left( x,t\right) =\frac{\partial v}{%
\partial \nu }\left( x,t\right) =0 & \text{on }\partial \Omega _{t}\times
\left( 0,T\right) ,\smallskip \\ 
u\left( y,0\right) =u_{0}(y)\geqslant 0\text{, }v\left( y,0\right)
=v_{0}(y)\geqslant 0 & \text{in }\overline{\Omega }_{0},%
\end{array}%
\right.  \label{main_system}
\end{equation}%
where $T>0$, $%
d_{1},d_{2}>0$, and the functions $f,g$ belong to $C^{1}\left( \mathbb{R}_{+}^{2};%
\mathbb{R}\right) $. The spatial domain \( \Omega_t \subset \mathbb{R}^N \) (\( N \geq 1 \)) is a bounded, time-dependent domain with a smooth evolving boundary \( \partial \Omega_t \). Here, $x:=x\left( t\right) =(x_{1}\left( t\right) ,\dots ,x_{N}\left(
t\right) )$ and $\nu $ is the unit outer normal to $\partial \Omega _{t}$. Here and in what follows, $\Omega_t\times(0,T)$ and $\partial\Omega_t\times(0,T)$ stand for $\bigcup_{0<t<T}(\Omega_t\times\{t\})$ and $\bigcup_{0<t<T}(\partial\Omega_t\times\{t\})$, respectively.
This evolving domain can be mapped to a static reference domain \( \Omega_0 \) through a \( C^k \)-diffeomorphism \( \Xi_t: \Omega_0 \rightarrow \Omega_t \) with \( k \geq 2 \); additionally, we assume that the diffeomorphism \( \Xi_t \) is a \( C^2 \) function with respect to \( t \).
To derive the time evolution equations for a reaction-diffusion system on this dynamic domain, we apply the law of mass conservation to an elemental volume and use the Reynolds transport theorem. The volume change in \( \Omega_t \) induces a flow with velocity \( \vartheta(x, t) \). Consequently, the evolving domain introduces two additional terms into the conventional reaction-diffusion model: an advection term \( \vartheta \cdot \nabla u \), representing the transport of species \( u \) due to the flow velocity \( \vartheta \), and a dilution term \( u (\nabla \cdot \vartheta) \), accounting for the local volume change (cf. \cite{Crampin1999}). Here, the dot notation \( (\cdot) \) denotes the scalar product in \( \mathbb{R}^N \).

 R. H. Martin first posed the problem of the global existence of solutions on fixed domains for reaction-diffusion systems with nonlinear terms of the form \( -f(u,v) = g(u,v) = u v^r \), as noted in \cite{Alikakos1979, Youkana1988, Hollis1987}. This sparked a range of significant studies, with or without constraints on the initial data. N. Alikakos \cite{Alikakos1979} first established the global existence and \( L^{\infty} \)-bounds of solutions for positive initial data when \( 1 \leq r \mathrel{<} \frac{N+2}{N} \). K. Masuda \cite{Masuda1983} extended this result, showing the global existence of solutions for all \( r \geq 1 \). A. Haraux and A. Youkana \cite{Youkana1988} further generalized Masuda's approach to nonlinearities of the form \( -f(u,v) = g(u,v) = u \psi(v) \), under the condition
\[
\lim\limits_{\eta \rightarrow \infty } \frac{\log \left( 1+\psi(\eta) \right) }{\eta } = 0.
\]
A notable advancement was made by A. Barabanova \cite{Barabanova1994}, who considered \( \psi(v) \leq e^{\alpha v} \). Further works on such nonlinearities, with and without additional diffusion terms, can be found in \cite{Pao1981, Hollis1987, Kirane1989, Kouachi2001, Rebiai2010, Abdelmalek2011, Rebiai2011, Abdelmalek2013, Djebara2019}.

The above studies, however, focused solely on fixed domains. The challenging question of the global existence of solutions on time-varying domains (see \cite{Kelkel2009}) was partially addressed by C. Venkataraman \textit{et al.} \cite{Venkataraman2012}. Building on J. Morgan's result for systems with two or more components and polynomial-growth nonlinearities \cite{Morgan1989}, they extended it to bounded, isotropically evolving domains in any dimension \( N \) with Neumann boundary conditions.

More recently, R. Douaifia \textit{et al.} \cite{Douaifia2021} established the global existence, uniqueness, and uniform boundedness of solutions to system (\ref{main_system}) with \( -f(u,v) = g(u,v) = u \psi(v) \), where \( \psi(v) \leq e^{\alpha v} \), in domains exhibiting unbounded growth, by extending the result of A. Barabanova \cite{Barabanova1994}. Moreover, under certain conditions on the domain growth, global asymptotic stability of the solutions was also demonstrated.

On fixed domains, the global existence of solutions to systems with control of mass has been studied extensively; see the survey \cite{Pierre2010} and the references therein. It is well known that quasi-positivity and mass control alone do not exclude blow-up in finite time \cite{PierreSchmitt2000}. K. Fellner, J. Morgan and B. Q. Tang \cite{Fellner2020} proved global existence for systems with quadratic nonlinearities in any space dimension. J. Morgan and B. Q. Tang \cite{MorganTang2020} and W. E. Fitzgibbon \textit{et al.} \cite{Fitzgibbon2021} considered nonlinearities of arbitrary polynomial growth under an intermediate sum condition; in \cite{Fitzgibbon2021}, the diffusion matrices may depend on space and time. In \cite{Douaifia2025}, we used a weighted sum condition for systems of three equations. On evolving domains, V. Sharma and J. V. Prajapat \cite{SharmaPrajapat2022} proved global existence for systems with mass transport type boundary conditions on domains with bounded dilational growth; their Theorem~3.2 for two components requires, among other assumptions, that $\lambda f+g\leq L_{\lambda}(1+u+v)$ for all sufficiently large $\lambda$. Bulk-surface systems on evolving domains were studied in \cite{Alphonse2018,Caetano2025}.

Our aim in this study is to extend the investigations of C. Venkataraman \textit{et al.} \cite
{Venkataraman2012} and to generalize the results of S. Kouachi and A. Youkana \cite{Kouachi2001} (in light of the modifications made by P. Quittner and P. Souplet to the work of S. Kouachi in their book \cite{Quittner2019}) in the framework of coupled reaction-diffusion systems on evolving domains. We prove the global existence and uniqueness of solutions to system (\ref{main_system}) on evolving domains with nonlinearities of polynomial growth, for every isotropic evolution with a positive scale factor of class $C^{2}$. The main feature of our result is that a weighted mass control condition, \ref{a6} below, is required for one value of $\lambda$ only, at or above an explicit threshold that depends on $d_1/d_2$, $N$ and the growth exponent $m$. It therefore applies to systems that do not satisfy the specific sufficient conditions discussed below from \cite{Venkataraman2012} and \cite{SharmaPrajapat2022}; see Remark \ref{Rem_comparison}. If the constants in \ref{a5} and \ref{a6} vanish, we also show that the solutions are bounded uniformly in time, provided that the scale factor is bounded above and away from zero and has a bounded derivative (Theorem \ref{Thm_uniform}).
In the remainder of the paper, we adopt the
notation $\mathbb{R}_{+}:=[0,+\infty )$, $\mathbb{R}_{+}^{\ast
}:=(0,+\infty )$, $\mathbb{N}:=\{1,2,\ldots\}$, and consider the following assumptions:

\begin{enumerate}[label=($\mathcal{A}${{\arabic*}})]
\item \label{a1}The flow velocity $\vartheta \left( x,t\right) $ is
identical to the domain velocity, i.e., $\vartheta =\displaystyle\frac{\mathrm{d}x}{%
\mathrm{d}t}$.

\item \label{a2}The domain deformation is isotropic, i.e., the diffeomorphism $\Xi
_{t}$ satisfies
\begin{equation}
x=\Xi _{t}\left( y\right) =\chi \left( t\right) y,\ y\in \Omega _{0},\ x\in
\Omega _{t},\ t\geq 0.
\end{equation}

\item \label{a3}$\chi \in C^{2}\left( \mathbb{R}_{+};\mathbb{R}_{+}^{\ast
}\right) $, and $\chi \left( 0\right) =1$.

\item \label{a4}The nonlinearities $f$ and $g$ satisfy the quasi-positivity condition, i.e.,
\begin{equation}
 f(0 ,\eta ),g(\xi ,0 ) \geq 0,\  \forall
\left( \xi ,\eta \right) \in \mathbb{R}_{+}^{2}.
\end{equation}

\item \label{a5}The nonlinearities $f$ and $g$ satisfy a mass control condition, i.e., there exists $C_1\geq 0$ such that
\begin{equation}
 f(\xi ,\eta )+g(\xi ,\eta )\leq C_1(1+\xi +\eta ),\  \forall
\left( \xi ,\eta \right) \in \mathbb{R}_{+}^{2}.
\end{equation}

\item \label{a6}There exists $C_2\geq 0$ such that
\begin{equation}
\lambda f(\xi ,\eta )+g(\xi ,\eta )\leq C_2(1+\xi +\eta ),\  \forall
\left( \xi ,\eta \right) \in \mathbb{R}_{+}^{2},
\end{equation}
for some $\lambda>1$.

\item \label{a7}The nonlinearities $f$ and $g$ have polynomial growth, i.e., there exist a real number $m\geq 1$ and $C_3>0$ such that
\begin{equation}
 |f(\xi ,\eta )|,|g(\xi ,\eta )|\leq C_3(1+\xi +\eta )^m,\  \forall
\left( \xi ,\eta \right) \in \mathbb{R}_{+}^{2}.
\end{equation}
\end{enumerate}

\begin{remark}\label{remark1}
From assumptions \ref{a1}-\ref{a3}, the flow velocity $\vartheta $ has
the explicit form%
\begin{equation}
\vartheta (x,t)=\frac{\dot{\chi}\left( t\right) }{\chi \left( t\right) }x,\
x\in \Omega _{t},\ t\geq 0,
\end{equation}%
where $\dot{\chi}\left( t\right) =\frac{\mathrm{d}\chi \left( t\right) }{%
\mathrm{d}t}$. Thus, the divergence of the flow velocity takes the form $\nabla \cdot\vartheta =N\frac{\dot{\chi}\left( t\right) }{\chi
\left( t\right) }$, which is positive whenever the domain is growing, i.e., $\dot{\chi}(t)>0$.
\end{remark}

\begin{remark}
From assumptions \ref{a1}-\ref{a3}, we note that the evolution of the domain over time is arbitrary, apart from being isotropic. This covers several natural
phenomena, such as those exhibiting linear, logistic, or exponential growth.
\end{remark}

By means of the diffeomorphism $\Xi _{t}$, the functions $u$ and $v$ can be
mapped to the new functions defined by%
\begin{equation}
\label{SpTransrfm1}
\begin{matrix}
\overline{u}(y,t):=u\left( \Xi _{t}\left( y\right) ,t\right) =u\left(
x,t\right) ,  \\
\overline{v}(y,t):=v\left( \Xi _{t}\left( y\right) ,t\right) =v\left(
x,t\right) .
\end{matrix}
\end{equation}
Then
\begin{equation}
\label{SpTransrfm2}
\displaystyle \frac{\partial w}{\partial t}=\displaystyle \frac{\partial \overline{w}}{\partial t}+\nabla \overline{w}\cdot\displaystyle \frac{\partial \Xi_{t}^{-1}(x)}{\partial t}=\displaystyle \frac{\partial \overline{w}}{\partial t}-\vartheta\cdot\nabla w,
\end{equation}
\begin{equation}
\label{SpTransrfm3}
\nabla\cdot(\vartheta w)=\vartheta\cdot\nabla w+w(\nabla\cdot\vartheta)=\vartheta\cdot\nabla w+N\displaystyle\frac{\dot{\chi}(t)}{\chi(t)}\overline{w},
\end{equation}
\begin{equation}
\label{SpTransrfm4}
\Delta w=\displaystyle \sum_{j=1}^{N} \left(\mathcal{H}_{y}\overline{w}\displaystyle \frac{\partial \Xi_{t}^{-1}(x)}{\partial x_{j}}\cdot\displaystyle \frac{\partial \Xi_{t}^{-1}(x)}{\partial x_{j}}+\nabla \overline{w}\cdot\displaystyle \frac{\partial^{2} \Xi_{t}^{-1}(x)}{\partial x_{j}^{2}} \right) =\displaystyle \frac{1}{\chi^{2}(t)}\Delta \overline{w},
\end{equation}
where $w=u$ or $w=v$, the operators $\nabla$ and $\Delta$ are taken with respect to $y$ when they act on $\overline{w}$, and $\mathcal{H}_{y}\overline{w}$ denotes the Hessian matrix of $\overline{w}$. Therefore,
system (\ref{main_system}) can be transformed
into the following auxiliary reaction-diffusion system over the static
reference domain $\Omega _{0}$:%
\begin{equation}
\left \{
\begin{array}{ll}
\displaystyle\frac{\partial \overline{u}}{\partial t}-\frac{d_{1}}{\chi ^{2}(t)}\Delta
\overline{u} +N\frac{\dot{\chi}%
\left( t\right) }{\chi \left( t\right) }\overline{u}=f\left( \overline{u},\overline{v}\right) & \text{in }\Omega
_{0}\times \left( 0,T\right) ,\smallskip  \\
\displaystyle\frac{\partial \overline{v}}{\partial t}-\frac{d_{2}}{\chi ^{2}(t)}\Delta
\overline{v} +N\frac{\dot{\chi}%
\left( t\right) }{\chi \left( t\right) }\overline{v}=g\left( \overline{u},\overline{v}\right) & \text{in }\Omega
_{0}\times \left( 0,T\right) ,\smallskip  \\
\displaystyle\frac{\partial \overline{u}}{\partial \nu }\left( y,t\right) =\frac{\partial
\overline{v}}{\partial \nu }\left( y,t\right) =0 & \text{on }\partial \Omega
_{0}\times \left( 0,T\right) ,\smallskip  \\
\overline{u}\left( y,0\right) =\overline{u}_{0}\left( y\right) \geqslant 0%
\text{, }\overline{v}\left( y,0\right) =\overline{v}_{0}\left( y\right)
\geqslant 0 & \text{in }\overline{\Omega }_{0}.%
\end{array}%
\right.   \label{auxiliary_main_system}
\end{equation}%
Applying the change of variables (cf. \cite{Labadie2011}) $\widehat{u}\left( y,\varrho \right) :=%
\overline{u}\left( y,t\right) $, $\widehat{v}\left( y,\varrho \right) :=%
\overline{v}\left( y,t\right) $ with%
\begin{equation*}
\varrho (t):=\int_{0}^{t}\frac{ds}{\chi ^{2}\left( s\right) },
\end{equation*}
to system (\ref{auxiliary_main_system}) yields the following equivalent
reaction-diffusion system over $\Omega _{0}$:%
\begin{equation}
\left \{
\begin{array}{ll}
\displaystyle\frac{\partial \widehat{u}}{\partial t}-d_{1}\Delta \widehat{u}=\chi
^{2}\left( t\right) f\left( \widehat{u},\widehat{v}\right) -N\dot{\chi}%
\left( t\right) \chi \left( t\right) \widehat{u}=:F\left( \widehat{u},%
\widehat{v}\right)  & \text{in }\Omega _{0}\times \left( 0,\overline{T}%
\right) ,\smallskip  \\
\displaystyle\frac{\partial \widehat{v}}{\partial t}-d_{2}\Delta \widehat{v}=\chi
^{2}\left( t\right) g\left( \widehat{u},\widehat{v}\right) -N\dot{\chi}%
\left( t\right) \chi \left( t\right) \widehat{v}=:G\left( \widehat{u},%
\widehat{v}\right)  & \text{in }\Omega _{0}\times \left( 0,\overline{T}%
\right) ,\smallskip  \\
\displaystyle\frac{\partial \widehat{u}}{\partial \nu }\left( y,t\right) =\frac{\partial
\widehat{v}}{\partial \nu }\left( y,t\right) =0 & \text{on }\partial \Omega
_{0}\times \left( 0,\overline{T}\right) ,\smallskip  \\
\widehat{u}\left( y,0\right) =\widehat{u}_{0}\left( y\right) \geqslant 0%
\text{, }\widehat{v}\left( y,0\right) =\widehat{v}_{0}\left( y\right)
\geqslant 0 & \text{in }\overline{\Omega }_{0},%
\end{array}%
\right.   \label{main_Model_onfixedD}
\end{equation}%
where $\overline{T}=\varrho \left( T\right) $. Here, with a slight abuse of notation, the new time variable $\varrho$ is again denoted by $t$, and $\chi(t)$, $\dot{\chi}(t)$ stand for $\chi(\varrho^{-1}(t))$, $\dot{\chi}(\varrho^{-1}(t))$; in particular, $F$ and $G$ also depend on $t$. The times $t\in[0,\infty)$ of system (\ref{main_system}) correspond to the times $t\in[0,\overline{T}_{\infty})$ of system (\ref{main_Model_onfixedD}), where $\overline{T}_{\infty}:=\lim_{t\rightarrow\infty}\varrho(t)\in(0,\infty]$. Accordingly, a solution of (\ref{main_Model_onfixedD}) is called global if it exists on $[0,\overline{T}_{\infty})$.

\section{Preliminaries}

Throughout the paper, a \emph{classical solution} of (\ref{main_Model_onfixedD}) on $[0,T)$ with initial data in $L^{\infty}(\Omega_0)$ is a pair $(\widehat{u},\widehat{v})$ that is bounded on $\Omega_0\times(0,T')$ for every $T'<T$, satisfies the equations and the boundary conditions in the classical sense for $0<t<T$, and attains the initial data in the sense that $\widehat{u}(.,t)\rightarrow\widehat{u}_0$ and $\widehat{v}(.,t)\rightarrow\widehat{v}_0$ in $L^{r}(\Omega_0)$ as $t\rightarrow 0$, for every $r\in[1,\infty)$. Classical solutions of (\ref{main_system}) are defined in the same way by means of (\ref{SpTransrfm1}).

According to the assumptions stated above, the nonlinearity $\left(
F,G\right) $ is quasi-positive. Hence, assuming that $%
\widehat{u}_{0},\widehat{v}_{0}\in L^{\infty }\left( \Omega _{0}\right) $,
it is classical that system (\ref{main_Model_onfixedD}) has a unique local nonnegative classical solution on $[0,\overline{T}%
_{max})$, where $\overline{T}_{max}\mathrel{\in}(0,\overline{T}_{\infty}]$ is the maximal existence time; moreover, if $\overline{T}_{max}<\overline{T}_{\infty}$, then the solution blows up in $%
L^{\infty }\left( \Omega _{0}\right) $ as $t\rightarrow\overline{T}_{max}$ (see, e.g., \cite{Henry1981,Rothe1984}%
). The equivalence of systems (\ref{main_system}) and (\ref%
{main_Model_onfixedD}) leads to the following result.

\begin{theorem}
Suppose that $u_{0},v_{0}\in L^{\infty }\left( \Omega _{0};\mathbb{R}_{+}\right) $ and \ref{a1}-\ref{a4} are satisfied. Then, system (\ref{main_system}) admits a unique
nonnegative classical solution $\left( u,v\right) $ on $\Omega _{t}\times %
\left[ 0,T_{max}\right) $, where $0<T_{max}\leqslant \infty $. 
\end{theorem}

\section{Existence of global solutions}

To prove the global existence of solutions to the original system (\ref%
{main_system}), it suffices to prove the global existence of solutions to
the equivalent system (\ref{main_Model_onfixedD}). To exclude $\overline T_{max}<\overline T_\infty$, we derive a uniform estimate for $\left \Vert G\left( \widehat{u},%
\widehat{v}\right) \right \Vert _{L^{q}\left( \Omega _{0}\right) }$ and $\left \Vert F\left( \widehat{u},%
\widehat{v}\right) \right \Vert _{L^{q}\left( \Omega _{0}\right) }$ on $\left[
0,\overline{T}_{max}\right) $ for some $q>\frac{N+2}{2}$. For this purpose, we
use the following candidate Lyapunov functional (cf. \cite{Kouachi2001b}):
\begin{equation}\label{LyapKouachi1}
\mathcal{L}(t)=\int_{\Omega_{0}} \mathcal{H}_{p}(\widehat{u}(y, t), \widehat{v}(y, t)) d y,
\end{equation}
where
\begin{equation}\label{LyapKouachi2}
    \mathcal{H}_{p}(\widehat{u}, \widehat{v})=\sum_{i=0}^{p} C_{p}^{i} \mathcal{K}^{i^{2}-i} \widehat{u}^{i} \widehat{v}^{p-i},
\end{equation}
with $C_{p}^{i}$ the binomial coefficients, $p$ a positive integer, and $\mathcal{K}$ a positive constant such that
\begin{equation}\label{LyapKouachi_CondK}
    \mathcal{K} \geq \displaystyle\frac{(d_1+d_2)}{2 \sqrt{d_1 d_2}}.
\end{equation}

We are now ready to state the main result of this paper:

\begin{theorem}
\label{main_Theo} We assume that the conditions \ref{a1}-\ref{a7} hold, with
\begin{equation}
\label{Cond_lambda}
\lambda \geq \widehat{\lambda}(d_1, d_2, N, p):=\left[\frac{(d_1+d_2)^2}{4 d_1 d_2}\right]^{p-1} \geq 1,
\end{equation}
where 
\begin{equation}
\label{Cond_p}
    p= \min\left\{ l\in \mathbb{N} \ : \ l> \displaystyle\frac{m(N+2)}{2} \right\}.
\end{equation}
Then, for all $u_{0},v_{0}\in L^{\infty }\left( \Omega _{0};\mathbb{R}_{+}\right) $, the
system (\ref{main_system}) has a unique nonnegative global classical solution.
\end{theorem}
The proof of the theorem is based on the following results.

\begin{proposition}
\label{L_upperBound}
Let $p$ be any positive integer. Assume that \ref{a3} holds and that $f,g$ satisfy \ref{a4}-\ref{a7}, for some $\lambda \geq \mathcal{K}^{2(p-1)}$.
Let $\left( \widehat{u},\widehat{v}\right) $ be the solution of (\ref%
{main_Model_onfixedD}) on $\left[ 0,\overline{T}_{max}\right) $. Then, for each $0<\overline T^*<\overline T_{max}$, there
exists a positive constant $\beta$ such that the functional $\mathcal{L}$ defined by (\ref{LyapKouachi1})-(\ref{LyapKouachi_CondK}) satisfies%
\begin{equation}
\mathcal L(t)\leq\beta,\qquad 0\leq t\leq\overline T^*.
\label{L_differential_inequality}
\end{equation}
Moreover, if $\overline{T}_{max}<\overline{T}_{\infty}$, then $\beta$ can be chosen independently of $\overline{T}^{\ast }$.
\end{proposition}

\begin{proof}Let \( \widehat{w} = \mathcal{K} \widehat{v} \) and \( \widetilde{\mathcal{L}}(t) = \mathcal{K}^p \mathcal{L}(t) \). We get:
\begin{equation*}
    \mathcal{K}^{p} \mathcal{H}_{p}(\widehat{u}, \widehat{v})=\sum_{i=0}^{p} C_{p}^{i} \mathcal{K}^{i^{2}} \widehat{u}^{i} \widehat{w}^{p-i},
\end{equation*}
and  $\widehat{w}$ solves the following initial-boundary value problem:

\begin{equation}
\left \{
\begin{array}{ll}
\displaystyle\frac{\partial \widehat{w}}{\partial t}-d_{2}\Delta \widehat{w}=\mathcal{K}G\left( \widehat{u},%
\widehat{v}\right)  & \text{in }\Omega _{0}\times \left( 0,\overline{T}%
\right) ,\smallskip  \\
\displaystyle\frac{\partial
\widehat{w}}{\partial \nu }\left( y,t\right) =0 & \text{on }\partial \Omega
_{0}\times \left( 0,\overline{T}\right) ,\smallskip  \\
\widehat{w}\left( y,0\right) =\mathcal{K}\widehat{v}_{0}\left( y\right)
\geqslant 0 & \text{in }\overline{\Omega }_{0}.%
\end{array}%
\right. 
\end{equation}%

By taking the derivative of the functional $\widetilde{\mathcal{L}}$ with respect to $t$, we obtain
\begin{equation}
\label{dL_I12}
    \begin{aligned}
\frac{\mathrm{d}}{\mathrm{d}t}\widetilde{\mathcal{L}}(t)&= \int_{\Omega_{0}}\left[\sum_{i=1}^{p}\left(i C_{p}^{i} \mathcal{K}^{i^{2}} \widehat{u}^{i-1} \widehat{w}^{p-i}\right) \frac{\partial \widehat{u}}{\partial t}+\sum_{i=0}^{p-1}\left((p-i) C_{p}^{i} \mathcal{K}^{i^{2}} \widehat{u}^{i} \widehat{w}^{p-i-1}\right) \frac{\partial \widehat{w}}{\partial t}\right]\, d y \\
&= \int_{\Omega_{0}} \sum_{i=1}^{p}\left(i C_{p}^{i} \mathcal{K}^{i^{2}} \widehat{u}^{i-1} \widehat{w}^{p-i}\right)(d_1 \Delta \widehat{u}+F(\widehat{u}, \widehat{v})) \, dy \\
& \ \ \ +\int_{\Omega_{0}} \sum_{i=1}^{p}\left((p-i+1) C_{p}^{i-1} \mathcal{K}^{(i-1)^{2}} \widehat{u}^{i-1} \widehat{w}^{p-i}\right)(d_2 \Delta \widehat{w}+\mathcal{K}G(\widehat{u}, \widehat{v})) \, dy \\
&= \int_{\Omega_{0}}\sum_{i=1}^{p}\left[ d_1 i C_{p}^{i} \mathcal{K}^{i^{2}} \widehat{u}^{i-1} \widehat{w}^{p-i} \Delta \widehat{u}+d_2(p-i+1) C_{p}^{i-1} \mathcal{K}^{(i-1)^{2}} \widehat{u}^{i-1} \widehat{w}^{p-i} \Delta \widehat{w}\right] \, dy \\
& \ \ \ +\int_{\Omega_{0}}\sum_{i=1}^{p}\left[ i C_{p}^{i} \mathcal{K}^{i^{2}} \widehat{u}^{i-1} \widehat{w}^{p-i} F(\widehat{u}, \widehat{v})+(p-i+1) C_{p}^{i-1} \mathcal{K}^{(i-1)^{2}+1} \widehat{u}^{i-1} \widehat{w}^{p-i} G(\widehat{u}, \widehat{v})\right] \, dy \\
&=: \mathcal{I}_{1}+\mathcal{I}_{2}.
\end{aligned}
\end{equation}
By applying Green's formula and using the homogeneous Neumann boundary conditions, we get
$$
\mathcal{I}_{1}=-\int_{\Omega_{0}}\left(\mathcal{A}|\nabla \widehat{u}|^{2}+\mathcal{B} \nabla \widehat{u} \cdot \nabla \widehat{w}+\mathcal{C}|\nabla \widehat{w}|^{2}\right) \, dy,
$$

where

$$
\begin{gathered}
\mathcal{A}=\sum_{i=2}^{p} d_1 i(i-1) C_{p}^{i} \mathcal{K}^{i^{2}} \widehat{u}^{i-2} \widehat{w}^{p-i}, \\
\mathcal{B}=\sum_{i=1}^{p-1} d_1 i(p-i) C_{p}^{i} \mathcal{K}^{i^{2}} \widehat{u}^{i-1} \widehat{w}^{p-i-1}+\sum_{i=2}^{p} d_2(i-1)(p-i+1) C_{p}^{i-1} \mathcal{K}^{(i-1)^{2}} \widehat{u}^{i-2} \widehat{w}^{p-i}, \\
\mathcal{C}=\sum_{i=1}^{p-1} d_2(p-i)(p-i+1) C_{p}^{i-1} \mathcal{K}^{(i-1)^{2}} \widehat{u}^{i-1} \widehat{w}^{p-i-1}.
\end{gathered}
$$

If $p=1$, these sums are empty and $\mathcal{I}_{1}=0$; hence, let $p\geq 2$ in the derivation of (\ref{I1_nonpositive}). Using the identities

\begin{equation}
\begin{array}{ll}
i C_{p}^{i}=p C_{p-1}^{i-1}, &  i=1, \ldots, p, \\
(p-i) C_{p}^{i}=p C_{p-1}^{i}, & i=0, \ldots, p-1,
\end{array}\label{Combinaison_LyapFuncKouachi}
\end{equation}
we obtain
\begin{equation*}
    \mathcal{A}=d_1 p(p-1) \sum_{i=2}^{p} C_{p-2}^{i-2} \mathcal{K}^{i^{2}} \widehat{u}^{i-2} \widehat{w}^{p-i},
\end{equation*}

\begin{equation*}
    \begin{aligned}
\mathcal{B}= & d_1 p(p-1) \sum_{i=1}^{p-1} C_{p-2}^{i-1} \mathcal{K}^{i^{2}} \widehat{u}^{i-1} \widehat{w}^{p-i-1} \\
& +d_2 p(p-1) \sum_{i=2}^{p} C_{p-2}^{i-2} \mathcal{K}^{(i-1)^{2}} \widehat{u}^{i-2} \widehat{w}^{p-i} \\
=: & \mathcal{B}_{1}+\mathcal{B}_{2},
\end{aligned}
\end{equation*}
and
\begin{equation*}
    \mathcal{C}=d_2 p(p-1) \sum_{i=1}^{p-1} C_{p-2}^{i-1} \mathcal{K}^{(i-1)^{2}} \widehat{u}^{i-1} \widehat{w}^{p-i-1}.
\end{equation*}
By substituting $j=i-2$, we get
\begin{equation*}
    \begin{aligned}
& \mathcal{A}=d_1 p(p-1) \sum_{j=0}^{p-2} C_{p-2}^{j} \mathcal{K}^{(j+2)^{2}} \widehat{u}^{j} \widehat{w}^{p-j-2}, \\
& \mathcal{B}_{2}=d_2 p(p-1) \sum_{j=0}^{p-2} C_{p-2}^{j} \mathcal{K}^{(j+1)^{2}} \widehat{u}^{j} \widehat{w}^{p-j-2},
\end{aligned}
\end{equation*}
and, similarly, by substituting $j=i-1$, we arrive at
    \begin{align*}
        \mathcal{B}_{1}&=d_1 p(p-1) \sum_{j=0}^{p-2} C_{p-2}^{j} \mathcal{K}^{(j+1)^{2}} \widehat{u}^{j} \widehat{w}^{p-j-2}, \\
    \mathcal{C}&=d_2 p(p-1) \sum_{j=0}^{p-2} C_{p-2}^{j} \mathcal{K}^{j^{2}} \widehat{u}^{j} \widehat{w}^{p-j-2}.
    \end{align*}
Accordingly,
\begin{equation*}
\mathcal{I}_1=-p  (p-1) \sum_{j=0}^{p-2} C_{p-2}^{j} \int_{\Omega_0} \widehat{u}^{j} \widehat{w}^{p-j-2} \mathcal{Q}_j\left(\nabla\widehat{u},\nabla\widehat{w}\right)  \, dy,
\end{equation*}   
where
\begin{equation*}
    \mathcal{Q}_j\left(\nabla\widehat{u},\nabla\widehat{w}\right)=d_1 \mathcal{K}^{(j+2)^{2}}|\nabla \widehat{u}|^{2}+(d_1+d_2) \mathcal{K}^{(j+1)^{2}} \nabla \widehat{u} \cdot \nabla \widehat{w}+d_2 \mathcal{K}^{j^{2}}|\nabla \widehat{w}|^{2}.
\end{equation*}
The quadratic forms $\mathcal{Q}_j\left(\nabla\widehat{u},\nabla\widehat{w}\right)$ (with respect to $\nabla \widehat{u}$ and $\nabla \widehat{w}$) are nonnegative, since
\begin{equation*}
    \left((d_1+d_2) \mathcal{K}^{(j+1)^{2}}\right)^{2}-4 d_1 d_2 \mathcal{K}^{j^{2}} \mathcal{K}^{(j+2)^{2}}=\mathcal{K}^{2 j^{2}+4 j+2}\left((d_1+d_2)^{2}-4 d_1 d_2\mathcal{K}^{2}\right) \leq 0,
\end{equation*}
for $j=0,1, \ldots, p-2$, by (\ref{LyapKouachi_CondK}). It follows that
\begin{equation}
\label{I1_nonpositive}
    \mathcal{I}_1\leq 0.
\end{equation}
On the other hand, by using both relations in (\ref{Combinaison_LyapFuncKouachi}), we get
\begin{align*}
    \mathcal{I}_2 & = p \sum_{i=1}^{p} C_{p-1}^{i-1} \int_{\Omega_0}\left(\mathcal{K}^{i^{2}} F(\widehat{u}, \widehat{v})+\mathcal{K}^{(i-1)^{2}+1} G(\widehat{u}, \widehat{v})\right) \widehat{u}^{i-1} \widehat{w}^{p-i}  \, dy  \\
         & = p \sum_{i=1}^{p} C_{p-1}^{i-1} \int_{\Omega_0}\mathcal{K}^{(i-1)^{2}+1}\left(\mathcal{K}^{2(i-1)} F(\widehat{u}, \widehat{v})+ G(\widehat{u}, \widehat{v})\right) \widehat{u}^{i-1} \widehat{w}^{p-i}  \, dy.
\end{align*}
Since \ref{a5} and \ref{a6} imply
\begin{equation}
\label{Convex_comb}
\lambda^* f(\xi ,\eta )+g(\xi ,\eta )\leq \max\{C_1,C_2\}(1+\xi +\eta ),\  \forall
\left( \xi ,\eta \right) \in \mathbb{R}_{+}^{2},
\end{equation}
for all $\lambda^* \in[1, \lambda]$, we deduce that
\begin{equation}
\label{I2_enq}
    \begin{aligned}
    \mathcal{I}_2 & = p \sum_{i=1}^{p} C_{p-1}^{i-1} \int_{\Omega_0}\mathcal{K}^{(i-1)^{2}+1}\left(\mathcal{K}^{2(i-1)} F(\widehat{u}, \widehat{v})+ G(\widehat{u}, \widehat{v})\right) \widehat{u}^{i-1} \widehat{w}^{p-i}  \, dy  \\
& \leq M_1^2 p \sum_{i=1}^{p} C_{p-1}^{i-1} \int_{\Omega_0}\mathcal{K}^{(i-1)^{2}+1}\max\{C_1,C_2\}\left(1+\widehat{u}+\widehat{v}\right) \widehat{u}^{i-1} \widehat{w}^{p-i}  \, dy \\
    & \ \ \ +N M_1 M_2 p \sum_{i=1}^{p} C_{p-1}^{i-1} \int_{\Omega_0}\mathcal{K}^{(i-1)^{2}+1}\left(\mathcal{K}^{2(i-1)} \widehat{u}+ \widehat{v}\right) \widehat{u}^{i-1} \widehat{w}^{p-i}  \, dy \\
    & \leq M_3  \int_{\Omega_0}\sum_{i=1}^{p} \mathcal{K}^{p-i}C_{p-1}^{i-1}\left(1+\widehat{u}+ \widehat{v}\right) \widehat{u}^{i-1} \widehat{v}^{p-i}  \, dy ,
\end{aligned}
\end{equation}
where $M_1:=\|\chi\|_{L^{\infty}(\lbrack 0,\overline{T}^{\ast }\rbrack)}$, $M_2:=\|\dot{\chi}\|_{L^{\infty}(\lbrack 0,\overline{T}^{\ast }\rbrack)}$, and $M_3:=M_3(C_1,C_2,M_1,M_2,p,N,\mathcal{K})$ are nonnegative constants. Now, in order to establish that the functional $\widetilde{\mathcal{L}}(t)$ is uniformly bounded on the interval $\lbrack 0,\overline{T}^{\ast }\rbrack$, with $\
\overline{T}^{\ast }\in \left( 0,\overline{T}_{max}\right)$, we set $s:=\widehat{u}+\widehat{v}$. Since $\mathcal{K}\geq 1$ by (\ref{LyapKouachi_CondK}), we have
\begin{equation*}
\sum_{i=1}^{p} \mathcal{K}^{p-i}C_{p-1}^{i-1}\widehat{u}^{i-1} \widehat{v}^{p-i}=(\widehat{u}+\mathcal{K}\widehat{v})^{p-1}\leq\mathcal{K}^{p-1}s^{p-1}\quad\text{and}\quad s^{p}\leq\mathcal{H}_{p}(\widehat{u},\widehat{v})\leq\mathcal{K}^{p}\mathcal{H}_{p}(\widehat{u},\widehat{v}).
\end{equation*}
As $(1+s)s^{p-1}\leq 2(1+s^{p})$ for all $s\geq 0$, it follows from $(\ref{dL_I12})$, $(\ref{I1_nonpositive})$ and $(\ref{I2_enq})$ that
\begin{equation}
\label{Diff_LTild}
\frac{\mathrm{d}}{\mathrm{d}t}\widetilde{\mathcal{L}}(t) \leq 2M_3\mathcal{K}^{p-1}\int_{\Omega_0}(1+s^{p})\,dy\leq C_{4}\left(1+\widetilde{\mathcal{L}}(t)\right),\quad C_4:=2M_3\mathcal{K}^{p-1}\max\{1,|\Omega_0|\}.
\end{equation}
Since $\widetilde{\mathcal{L}}$ is continuous on $[0,\overline{T}^{\ast}]$, Gronwall's lemma yields
\begin{equation}
\mathcal{K}^p\mathcal{L}(t)=\widetilde{\mathcal{L}}\left( t\right) \leq \alpha:=e^{C_4\overline{T}^{\ast}}\left(1+\widetilde{\mathcal{L}}(0)\right),\  \forall t\in \lbrack 0,\overline{T}^{\ast }],\
\overline{T}^{\ast }\in \left( 0,\overline{T}_{max}\right) .
\end{equation}
Hence, the functional $\mathcal{L}$ is bounded above by $\beta:=\alpha\mathcal{K}^{-p}$ on the interval $\lbrack 0,\overline{T}^{\ast }\rbrack$. Finally, the constant $C_4$ depends on $\overline{T}^{\ast }$ only through $M_1$ and $M_2$. If $\overline{T}_{max}<\overline{T}_{\infty}$, then $\chi$ and $\dot{\chi}$ are bounded on $[0,\overline{T}_{max})$, so that $C_4$ can be chosen independently of $\overline{T}^{\ast }$. Replacing $\overline{T}^{\ast }$ by $\overline{T}_{max}$ in the definition of $\alpha$, we see that the same is true for $\alpha$ and $\beta$.
\hfill$\square$
\end{proof}

\begin{proposition}
\label{Prop_global}
    Assume that conditions \ref{a3}-\ref{a7} and (\ref{Cond_lambda})-(\ref{Cond_p}) hold.
Then, for all $\widehat{u}_{0},\widehat{v}_{0}\in L^{\infty }\left( \Omega _{0};\mathbb{R}_{+}\right) $, there exists a unique nonnegative global classical solution to (\ref{main_Model_onfixedD}).
\end{proposition}
\begin{proof}
Suppose, on the contrary, that $\overline{T}_{max}<\overline{T}_{\infty}$, and take $\mathcal{K}=\frac{d_1+d_2}{2\sqrt{d_1d_2}}$ in (\ref{LyapKouachi2}), so that $\mathcal{K}\geq 1$ and $\mathcal{K}^{2(p-1)}=\widehat{\lambda}\leq\lambda$. On the one hand, we have
\begin{equation}
    \|\widehat{u}(., t)+\widehat{v}(., t)+1\|^{p}_{L^{p}(\Omega_0)}=|\Omega_0|+\sum_{k=1}^{p}C_{p}^{k}\|\widehat{u}(., t)+\widehat{v}(., t)\|^{k}_{L^{k}(\Omega_0)}.
\end{equation}
Since, in view of $\mathcal{K}\geq 1$,
\begin{equation}
    \|\widehat{u}(., t)+\widehat{v}(., t)\|^{p}_{L^{p}(\Omega_0)} \leq \mathcal{L}(t), \quad \text { on }\left[ 0,\overline{T}_{max}\right),
\end{equation}
by virtue of Proposition \ref{L_upperBound}, applied with the integer $p$ given by (\ref{Cond_p}), we obtain
\begin{equation}
\|\widehat{u}(., t)+\widehat{v}(., t)\|^{p}_{L^{p}(\Omega_0)}\in L^{\infty}\left( 0,\overline{T}_{max}\right).
\end{equation}
Thus, since $\|\cdot\|_{L^{k}(\Omega_0)}\leq|\Omega_0|^{\frac{1}{k}-\frac{1}{p}}\|\cdot\|_{L^{p}(\Omega_0)}$ for $k\leq p$,
\begin{equation}
\label{uvp_bound}
\|\widehat{u}(., t)+\widehat{v}(., t)+1\|^{p}_{L^{p}(\Omega_0)}\in L^{\infty}\left( 0,\overline{T}_{max}\right).
\end{equation}
On the other hand, from \ref{a7} we get
\begin{equation}
\label{FGq_bound}
    \|F\left(\widehat{u}(., t),\widehat{v}(., t)\right)\|^{q}_{L^{q}(\Omega_0)},\|G\left(\widehat{u}(., t),\widehat{v}(., t) \right)\|^{q}_{L^{q}(\Omega_0)} \leq \gamma \|\widehat{u}(., t)+\widehat{v}(., t)+1\|^{p}_{L^{p}(\Omega_0)}, \quad \text { on }\left[ 0,\overline{T}_{max}\right),
\end{equation}
where $q=\displaystyle\frac{p}{m}{}>\frac{N+2}{2}$ and $\gamma>0$. On the finite time interval under consideration, (\ref{uvp_bound}) and (\ref{FGq_bound}) give $F,G\in L^q(\Omega_0\times(0,\overline T_{max}))$. The homogeneous Neumann heat evolutions of the initial data are bounded by the maximum principle. Subtracting them leaves equations with zero initial data. Parabolic $L^q$ regularity and the embedding of $W^{2,1}_q$ into $L^\infty$ for $q>(N+2)/2$ (see \cite{Kirane1983,Ladyzenskaja1968}) therefore bound both components up to $\overline T_{max}$. This contradicts the blow-up alternative. Hence $\overline T_{max}=\overline T_\infty$.
\hfill$\square$
\end{proof}

Theorem \ref{main_Theo} now follows from Proposition \ref{Prop_global} and the equivalence of systems (\ref{main_system}) and (\ref{main_Model_onfixedD}).

\begin{remark}
\label{Rem_weights}
Theorem \ref{main_Theo} remains true if \ref{a5} and \ref{a6} are replaced by the following condition: there exist $C\geq 0$ and $0<\lambda_1<\lambda_2$ with $\lambda_2/\lambda_1\geq\widehat{\lambda}$ such that
\begin{equation*}
\lambda_i f(\xi ,\eta )+g(\xi ,\eta )\leq C(1+\xi +\eta ),\quad \forall \left( \xi ,\eta \right) \in \mathbb{R}_{+}^{2},\quad i=1,2.
\end{equation*}
Indeed, $(\lambda_1u,v)$ solves a system of the form (\ref{main_system}) that satisfies \ref{a4}-\ref{a7} with $\lambda=\lambda_2/\lambda_1$. In particular, this condition is satisfied if such an estimate holds, with a constant depending on $\lambda$, for all sufficiently large $\lambda$, as assumed in \cite{SharmaPrajapat2022}.
\end{remark}

If the constants in \ref{a5} and \ref{a6} vanish, the functional $\mathcal L$ yields an explicit $L^p$ bound in terms of the scale factor and, under additional conditions on the domain evolution, uniform-in-time $L^\infty$ bounds.

\begin{theorem}
\label{Thm_uniform}
Let the assumptions of Theorem \ref{main_Theo} be satisfied with $C_1=C_2=0$ in \ref{a5} and \ref{a6}, and let $(u,v)$ be the global solution of (\ref{main_system}). Let $\mathcal{H}_{p}$ be given by (\ref{LyapKouachi2}) with $p$ from (\ref{Cond_p}) and $\mathcal{K}=\frac{d_1+d_2}{2\sqrt{d_1d_2}}$. Then, for all $t\geq 0$,
\begin{equation}
\label{Lp_decay}
\|u(.,t)+v(.,t)\|_{L^{p}(\Omega_t)}\leq\left(\int_{\Omega_0}\mathcal{H}_{p}(u_0,v_0)\,dy\right)^{1/p}\chi(t)^{-\frac{N(p-1)}{p}}.
\end{equation}
If, in addition,
\begin{equation}
\label{chi_bounded}
0<\inf_{t\geq 0}\chi(t)\leq\sup_{t\geq 0}\chi(t)<\infty\quad\text{and}\quad\sup_{t\geq 0}|\dot{\chi}(t)|<\infty,
\end{equation}
then $u$ and $v$ are bounded uniformly in time, i.e., $\sup_{t\geq 0}\left(\|u(.,t)\|_{L^{\infty}(\Omega_t)}+\|v(.,t)\|_{L^{\infty}(\Omega_t)}\right)<\infty$.
\end{theorem}
\begin{proof}
Let $t$ be the original time, let $(\overline{u},\overline{v})$ be the solution of (\ref{auxiliary_main_system}), and set $Y(t):=\int_{\Omega_0}\mathcal{H}_{p}(\overline{u},\overline{v})\,dy$. This function is continuous on $[0,\infty)$. We differentiate it for $t>0$ and argue as in the proof of Proposition \ref{L_upperBound}. The contribution of the diffusion terms is nonpositive and, by (\ref{Convex_comb}) with $C_1=C_2=0$, so is the contribution of $f$ and $g$. Since $\mathcal{H}_{p}$ is homogeneous of degree $p$, Euler's identity shows that the terms $N\frac{\dot{\chi}}{\chi}\overline{u}$ and $N\frac{\dot{\chi}}{\chi}\overline{v}$ contribute $-pN\frac{\dot{\chi}}{\chi}Y$. Therefore,
\begin{equation*}
\frac{\mathrm{d}}{\mathrm{d}t}\left(\chi(t)^{pN}Y(t)\right)\leq 0,\quad\text{and hence}\quad Y(t)\leq\chi(t)^{-pN}Y(0),\quad\forall t\geq 0.
\end{equation*}
As $\mathcal{K}\geq 1$, we have $(\overline{u}+\overline{v})^{p}\leq\mathcal{H}_{p}(\overline{u},\overline{v})$. Consequently, $\|u(.,t)+v(.,t)\|^{p}_{L^{p}(\Omega_t)}=\chi(t)^{N}\|\overline{u}(.,t)+\overline{v}(.,t)\|^{p}_{L^{p}(\Omega_0)}\leq\chi(t)^{-N(p-1)}Y(0)$, which is (\ref{Lp_decay}).

Now let (\ref{chi_bounded}) hold. Then $\overline{T}_{\infty}=\infty$. In the time variable of (\ref{main_Model_onfixedD}), the bound for $Y$ shows that $z:=1+\widehat{u}+\widehat{v}$ satisfies $B:=\sup_{t\geq 0}\|z(.,t)\|_{L^{p}(\Omega_0)}<\infty$. Moreover, $|F|+|G|\leq\gamma_1z^{m}$ with a constant $\gamma_1$ that does not depend on $t$, because $\chi$ and $\dot{\chi}$ are bounded. Let $t_0\geq 0$. The function $W:=(t-t_0)\widehat{u}$ satisfies $W(.,t_0)=0$, the homogeneous Neumann boundary condition, and
\begin{equation*}
\frac{\partial W}{\partial t}-d_1\Delta W=\widehat{u}+(t-t_0)F(\widehat{u},\widehat{v})\quad\text{in }\Omega_0\times(t_0,t_0+2).
\end{equation*}
The absolute value of the right-hand side is at most $(1+2\gamma_1)z^{m}$, and $\|z^{m}(.,t)\|_{L^{q}(\Omega_0)}=\|z(.,t)\|^{m}_{L^{p}(\Omega_0)}\leq B^{m}$, where $q=\frac{p}{m}>\frac{N+2}{2}$. Therefore, as in the proof of Proposition \ref{Prop_global}, the $L^q$ regularity and parabolic embedding of the heat operator (see \cite{Kirane1983,Ladyzenskaja1968}) yield $W\leq\gamma_2$, where $\gamma_2$ does not depend on $t_0$, because all the time intervals have the same length. Consequently, $\widehat{u}\leq W\leq\gamma_2$ on $\Omega_0\times[t_0+1,t_0+2)$ for every $t_0\geq 0$, i.e., $\widehat{u}\leq\gamma_2$ for all $t\geq 1$. The same argument applies to $\widehat{v}$. Since $z$ is bounded on $\Omega_0\times(0,1)$, the proof is complete.\hfill$\square$
\end{proof}

Condition (\ref{chi_bounded}) is satisfied, for example, for logistic growth and for periodic evolutions of the domain.

\section{Applications}

In this section, we apply Theorem \ref{main_Theo} to the following class of reaction-diffusion systems:
\begin{equation}
\label{App_system}
\left\{ 
\begin{array}{ll}
\displaystyle\frac{\partial u}{\partial t}+\nabla \cdot\left( \vartheta u\right) -d_{1}\Delta
u =f\left( u,v\right) & \text{in }\Omega _{t}\times \left( 0,T\right)
,\smallskip \\ 
\displaystyle\frac{\partial v}{\partial t}+\nabla \cdot\left( \vartheta v\right) -d_{2}\Delta
v =g\left( u,v\right) & \text{in }\Omega _{t}\times \left( 0,T\right)
,\smallskip \\ 
\displaystyle\frac{\partial u}{\partial \nu }\left( x,t\right) =\frac{\partial v}{%
\partial \nu }\left( x,t\right) =0 & \text{on }\partial \Omega _{t}\times
\left( 0,T\right) ,\smallskip \\ 
u\left( y,0\right) =u_{0}(y)\geqslant 0\text{, }v\left( y,0\right)
=v_{0}(y)\geqslant 0 & \text{in }\overline{\Omega }_{0},%
\end{array}%
\right.  
\end{equation}
where
\begin{align}
      f(u,v) &= a_{11}u + a_{12}v+ h_{1}(u,v)-h_{2}(u,v)+b_{1}, \\
      g(u,v) &= a_{21}u + a_{22}v+ h_{2}(u,v)-\delta h_{1}(u,v)+b_{2}, 
\end{align}
subject to the following constraints
\begin{equation}
\label{First_CondAppsystem}
    a_{11},a_{22}\in \mathbb{R}, \quad a_{12},a_{21},b_1,b_2\geq 0,
\end{equation}
\begin{equation}
    h_{1},h_{2} \in C^1\left(\mathbb{R}_{+}^2 ; \mathbb{R}_{+}\right),
\end{equation}
\begin{equation}
\label{h_vanish}
    h_{1}(0,v)=h_{2}(0,v)=h_{1}(u,0)=h_{2}(u,0)=0, \quad \forall (u,v)\in \mathbb{R}_{+}^{2},
\end{equation}
\begin{equation}
\label{h_growth}
    \exists \kappa \geq0, \mu \geq 1, \quad 
    h_{1}(u,v),h_{2}(u,v)\leq \kappa(1+u +v )^\mu,\  \forall (u,v) \in \mathbb{R}_{+}^{2},
\end{equation}
\begin{equation}
\label{Last_CondAppsystem}
\delta > \left[\frac{(d_1+d_2)^2}{4 d_1 d_2}\right]^{p^*-1}, \quad 
    p^*= \min\left\{ l\in \mathbb{N} \ : \ l> \displaystyle\frac{\mu(N+2)}{2} \right\}.
\end{equation}
As an immediate consequence of Theorem \ref{main_Theo}, we obtain the following result:
\begin{corollary}
\label{Crollarly1_app}
Assume that \ref{a1}-\ref{a3} are fulfilled.
Then, for all $u_{0},v_{0}\in L^{\infty }\left( \Omega _{0};\mathbb{R}_{+}\right) $, the
system (\ref{App_system})-(\ref{Last_CondAppsystem}) admits a unique, nonnegative, global classical solution.
\end{corollary}
\begin{proof}
We apply Theorem \ref{main_Theo} with $\lambda=\delta$ and $m=\mu$. Then $p=p^{*}$, and (\ref{Last_CondAppsystem}) gives $\delta>\widehat{\lambda}\geq 1$. Condition \ref{a4} follows from (\ref{First_CondAppsystem}) and (\ref{h_vanish}). Since $h_1,h_2\geq 0$ and $\delta>1$, we have
\begin{align*}
f+g&{}\leq(a_{11}+a_{21})u+(a_{12}+a_{22})v+b_1+b_2,\\
\delta f+g&{}\leq(\delta a_{11}+a_{21})u+(\delta a_{12}+a_{22})v+\delta b_1+b_2,
\end{align*}
so that \ref{a5} and \ref{a6} hold. Finally, \ref{a7} follows from (\ref{h_growth}) and $h_1,h_2\geq 0$.\hfill$\square$
\end{proof}
\begin{remark}
\label{Rem_comparison}
    The kinetics in equations (5.4)--(5.9), as presented in \cite{Venkataraman2012}, with two components and a nonnegative nonlinearity, represent a special case of (\ref{App_system})--(\ref{Last_CondAppsystem}) (by setting \( h_1 \equiv 0 \)). Corollary \ref{Crollarly1_app} also applies to systems that are not covered by the specific criteria compared here. For example, let $f(u,v)=u^{3}v-uv^{3}$ and $g(u,v)=uv^{3}-\delta u^{3}v$, i.e., $h_1=u^{3}v$, $h_2=uv^{3}$, $a_{ij}=b_i=0$ and $\mu=4$, with $\delta$ satisfying (\ref{Last_CondAppsystem}). The power-type Lyapunov functions considered in \cite{Venkataraman2012} are $H(u,v)=u^{p_1}+v^{p_2}$ with $p_1,p_2\geq 1$, and the condition $\nabla H\cdot(f,g)\leq k_5H+k_6$ imposed there forces $p_1=p_2=1$ (let $u\rightarrow\infty$ with $v=1$ if $p_1>1$, and with $v>0$ fixed so that $\delta p_2v^{p_2-1}<1$ if $p_1=1<p_2$). With $H=u+v$, the condition on the intermediate sums in \cite{Venkataraman2012}, with the sufficient restriction $r<2$ ($r<\frac{7}{3}$ if $N=1$), fails for both orderings of the components, because $f(2s,s)=6s^{4}$ and $g(s,Ms)=M(M^{2}-\delta)s^{4}$ with $M^{2}>\delta$. Moreover, $\lambda f+g=(\lambda-\delta)u^{3}v-(\lambda-1)uv^{3}$ is bounded above by a linear function of $u+v$ only if $1\leq\lambda\leq\delta$ (and $\lambda g+f$ only if $\frac{1}{\delta}\leq\lambda\leq 1$), whereas such a bound is required in \cite{SharmaPrajapat2022} for all sufficiently large $\lambda$. Conversely, the hypotheses of \cite{Venkataraman2012} are satisfied by systems, such as $f=-g=uv(u-v)(1+u+v)^{-3/2}$, that do not satisfy \ref{a6}.
\end{remark}

\subsection{Example 1}
This example extends the example given by P. Quittner and P. Souplet for fixed spatial domains (see \cite{Quittner2019}):
\begin{equation}
\label{App_system_Example1}
\left\{ 
\begin{array}{ll}
\displaystyle\frac{\partial u}{\partial t}+\nabla \cdot\left( \vartheta u\right) -d_{1}\Delta
u =u^{r_1}v^{s_1}-u^{r_2}v^{s_2} & \text{in }\Omega _{t}\times \left( 0,T\right)
,\smallskip \\ 
\displaystyle\frac{\partial v}{\partial t}+\nabla \cdot\left( \vartheta v\right) -d_{2}\Delta
v =u^{r_2}v^{s_2}-\delta u^{r_1}v^{s_1} & \text{in }\Omega _{t}\times \left( 0,T\right)
,\smallskip \\ 
\displaystyle\frac{\partial u}{\partial \nu }\left( x,t\right) =\frac{\partial v}{%
\partial \nu }\left( x,t\right) =0 & \text{on }\partial \Omega _{t}\times
\left( 0,T\right) ,\smallskip \\ 
u\left( y,0\right) =u_{0}(y)\geqslant 0\text{, }v\left( y,0\right)
=v_{0}(y)\geqslant 0 & \text{in }\overline{\Omega }_{0},%
\end{array}%
\right.  
\end{equation}
where
\begin{equation}
\label{Cond_Exam1}
    d_i > 0, \quad r_i, s_i \geq 1, \quad \text{for } i = 1, 2, \quad \text{and} \quad \delta \text{ satisfies } (\ref{Last_CondAppsystem}) \text{ with } \mu = \max(r_1 + s_1, r_2 + s_2).
\end{equation}

\begin{corollary}
\label{Crollarly2_app}
Assume that \ref{a1}-\ref{a3} are fulfilled.
Then, for all $u_{0},v_{0}\in L^{\infty }\left( \Omega _{0};\mathbb{R}_{+}\right) $, the
system (\ref{App_system_Example1})-(\ref{Cond_Exam1}) admits a unique, nonnegative, global classical solution. Moreover, if (\ref{chi_bounded}) holds, then the solution is bounded uniformly in time.
\end{corollary}
\begin{proof}
    This follows directly from Corollary \ref{Crollarly1_app}, since (\ref{App_system_Example1})-(\ref{Cond_Exam1}) is a special case of (\ref{App_system})--(\ref{Last_CondAppsystem}). Since $f+g=(1-\delta)u^{r_1}v^{s_1}\leq 0$ and $\delta f+g=(1-\delta)u^{r_2}v^{s_2}\leq 0$, the last assertion follows from Theorem \ref{Thm_uniform} with $\lambda=\delta$.\hfill$\square$
\end{proof}

\subsection{Example 2}
In this example, we apply the results obtained above to a Turing reaction-diffusion model that generates the spot patterns of leopards and jaguars (see \cite{LiuMaini2006}):
\begin{equation}
\label{App_system_Example2}
\left\{ 
\begin{array}{ll}
\displaystyle\frac{\partial u}{\partial t}+\nabla \cdot\left( \vartheta u\right) -d_{1}\Delta
u =\alpha u +v -r_{2}uv-\alpha r_{3}u v^{2} & \text{in }\Omega _{t}\times \left( 0,T\right)
,\smallskip \\ 
\displaystyle\frac{\partial v}{\partial t}+\nabla \cdot\left( \vartheta v\right) -d_{2}\Delta
v =\gamma  u +\beta v +r_{2}uv+\alpha r_{3}u v^{2} & \text{in }\Omega _{t}\times \left( 0,T\right)
,\smallskip \\ 
\displaystyle\frac{\partial u}{\partial \nu }\left( x,t\right) =\frac{\partial v}{%
\partial \nu }\left( x,t\right) =0 & \text{on }\partial \Omega _{t}\times
\left( 0,T\right) ,\smallskip \\ 
u\left( y,0\right) =u_{0}(y)\geqslant 0\text{, }v\left( y,0\right)
=v_{0}(y)\geqslant 0 & \text{in }\overline{\Omega }_{0},%
\end{array}%
\right.  
\end{equation}

where
\begin{equation}
\label{Cond_Exam2}
    \alpha \geq 0, \quad \beta \in \mathbb{R}, \quad \gamma \geq 0, \quad d_i > 0, \quad \text{for } i = 1, 2, \quad \text{and} \quad r_k \geq 0, \quad \text{for } k = 2, 3.
\end{equation}

\begin{corollary}
\label{Crollarly3_app}
Assume that \ref{a1}-\ref{a3} are fulfilled.
Then, for all $u_{0},v_{0}\in L^{\infty }\left( \Omega _{0};\mathbb{R}_{+}\right) $, the
system (\ref{App_system_Example2})-(\ref{Cond_Exam2}) admits a unique, nonnegative, global classical solution.
\end{corollary}
\begin{proof}
    This follows immediately from Corollary \ref{Crollarly1_app}, as (\ref{App_system_Example2})--(\ref{Cond_Exam2}) is a particular case of (\ref{App_system})--(\ref{Last_CondAppsystem}), with $h_1\equiv 0$, $h_2(u,v)=r_2uv+\alpha r_3uv^{2}$, $\mu=3$, and any $\delta$ satisfying (\ref{Last_CondAppsystem}).\hfill$\square$
\end{proof}

\section{Simulation Results}
In this section, we present the results of the numerical experiments conducted to illustrate our approach. The experiments were performed using the Finite Element Method (FEM). The problem is transformed to the static reference domain $\Omega_0$, as in (\ref{auxiliary_main_system}), and solved there by the implicit-explicit method of Lakkis, Madzvamuse and Venkataraman \cite{Lakkis2013}, in which the diffusion and the linear reaction terms are treated implicitly, and the nonlinear terms semi-implicitly, using the previous time step. All computations were carried out in GNU Octave.

\subsection{Turing spots on a growing disk}
\label{Sec_TuringSpots}
We now use system (\ref{App_system_Example2}) as a model of pattern formation on the growing domain $\Omega_t$. Its reaction terms, $f(u,v)=\alpha u+v-r_{2}uv-\alpha r_{3}uv^{2}$ and $g(u,v)=\gamma u+\beta v+r_{2}uv+\alpha r_{3}uv^{2}$, were used by Liu, Liaw and Maini \cite{LiuMaini2006} on a fixed domain to generate the spotted coat pattern of young leopards and jaguars. Their parameter set has $\gamma=-\alpha<0$, which is excluded by (\ref{Cond_Exam2}). We therefore keep only their values of $\alpha$, $r_2$ and $r_3$, choose $\gamma\geq 0$, and set
\begin{equation}
\label{Exampl2_para1}
    d_1=0.16, \quad d_2=0.002, \quad \alpha=0.899, \quad \beta=-1.5, \quad \gamma=0.1, \quad r_2=2, \quad r_3= 3.5.
\end{equation}
Condition (\ref{Cond_Exam2}) is then satisfied and, by Corollary \ref{Crollarly3_app}, the solution is unique, nonnegative and global. Theorem~\ref{Thm_uniform} does not apply, since $(f+g)(u,0)=0.999u>0$ for $u>0$. On the fixed unit disk, the unique positive constant steady state satisfies $v^*=1.998u^*$ and $\alpha r_3(v^*)^2+r_2v^*=\alpha+1.998$, giving $(u^*,v^*)\approx(0.347,0.693)$. The reaction Jacobian $J$ has trace $-1.292$ and determinant $2.204$ (rounded), so the equilibrium is stable without diffusion. For a Neumann eigenvalue $s$ of $-\Delta$, the trace of $J-s\,\mathrm{diag}(d_1,d_2)$ remains negative and its determinant is approximately $0.00032s^2-0.10900s+2.20402$. The unstable interval is approximately $(21.59,319.04)$. The continuous dispersion relation peaks at $s\approx91.86$, corresponding to a wavelength $2\pi/\sqrt{s}\approx0.66$ and a growth rate of $0.31$. On the disk, the square of the first positive zero of the Bessel derivative $J_8'$ gives $s\approx93.07$ within this interval. For stability analysis on growing domains, see \cite{Madzvamuse2008}.

\begin{figure}[!b]
	\centering
	\includegraphics[width=0.92\textwidth]{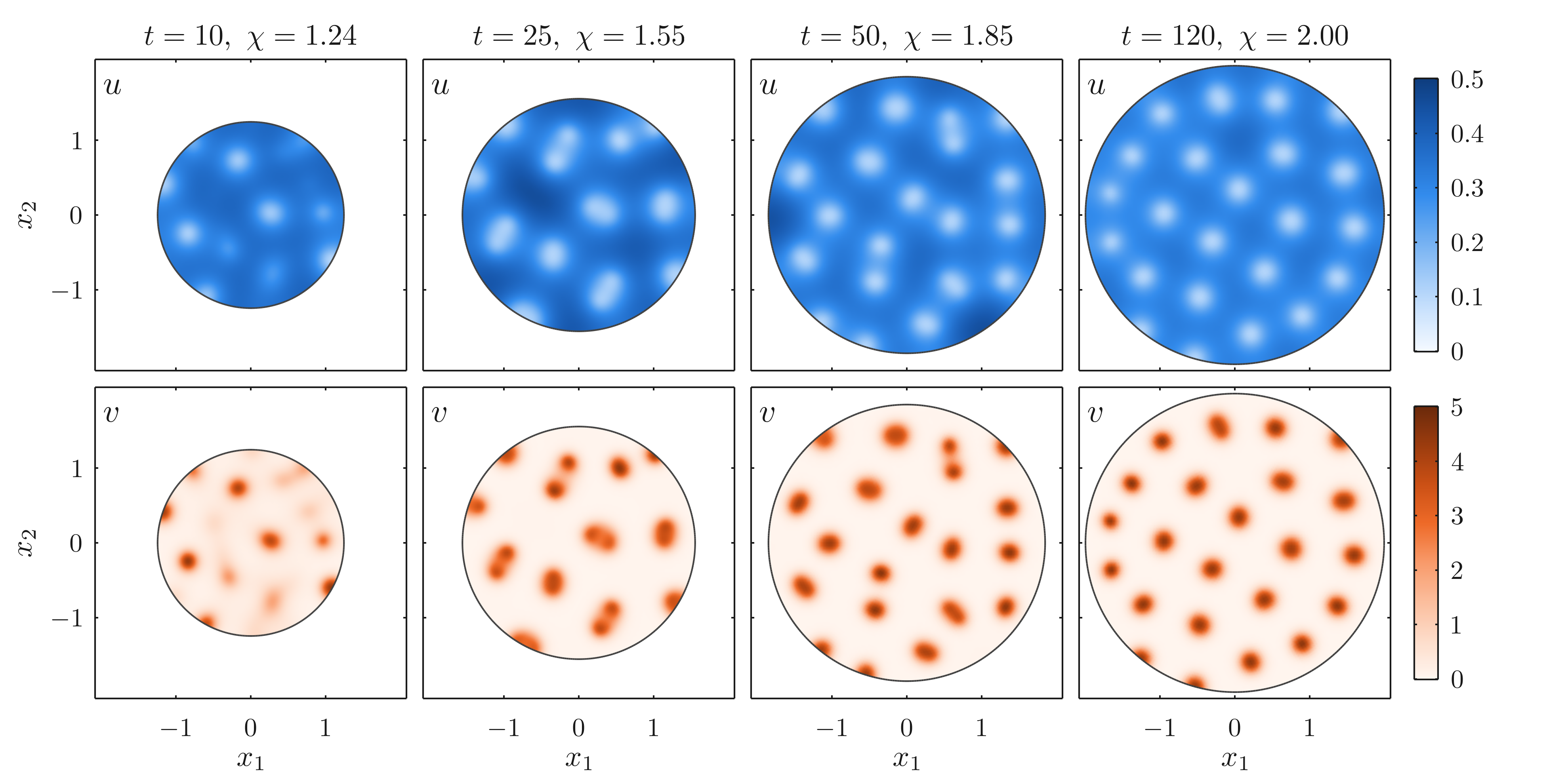}
	\caption{Solution $u$ (top) and $v$ (bottom) on the evolving domain $\Omega_t$ for the parameters (\ref{Exampl2_para1})-(\ref{Exampl2_para2}). All panels have the same axes.}
	\label{Fig_TuringSpots_uv}
\end{figure}

The reference domain is the open unit disk $\Omega_0=\left\{y\in\mathbb{R}^{2} \ : \ |y|<1\right\}$. To let the pattern develop while the domain grows, we choose the slow logistic growth
\begin{equation}
\label{Exampl2_para2}
    \chi(t)=\frac{2}{1+\exp{(-0.05\,t)}}, \quad t\in [0,120].
\end{equation}
As in \cite{LiuMaini2006}, the initial values $u_0$ and $v_0$ are random numbers, uniformly distributed in $[0,1]$ at each mesh node. We use piecewise linear elements on a mesh of 15000 triangles and 7651 nodes, and the time step $0.02$.

\begin{figure}[!ht]
	\centering
	\includegraphics[width=0.92\textwidth]{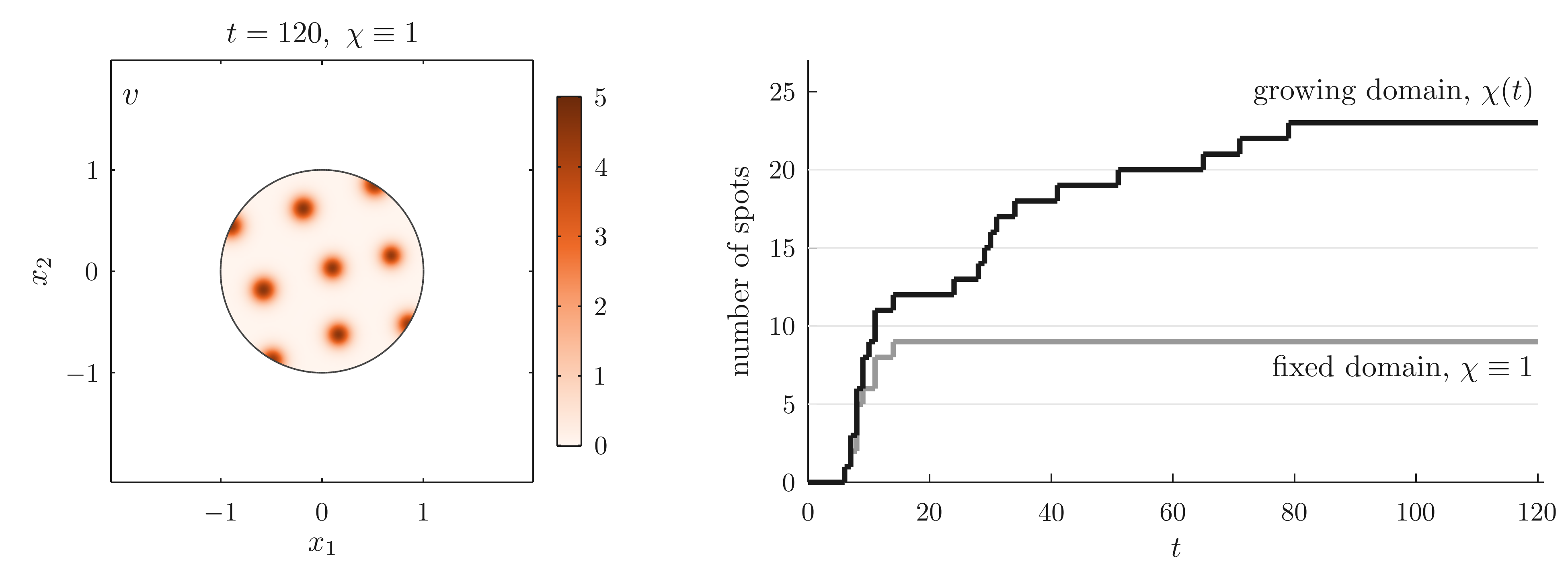}
	\caption{Effect of the domain growth. Left: $v$ at $t=120$ on the fixed domain, drawn as in Figure \ref{Fig_TuringSpots_uv}. Right: number of spots (connected regions where $v>2$) on the growing and on the fixed domain.}
	\label{Fig_TuringSpots_count}
\end{figure}

Figure~\ref{Fig_TuringSpots_uv} shows spots with high $v$ and low $u$. The elongated spots are consistent with splitting. Figure~\ref{Fig_TuringSpots_count} shows 12 spots at $t=20$, 18 at $t=40$ and 23 at $t=120$ on the growing disk. On the fixed disk ($\chi\equiv1$), the same initial data yield nine spots by $t\approx15$, and the count remains unchanged through $t=120$.

\FloatBarrier

\section{Conclusion}
This paper presents a comprehensive analysis of the global existence and uniqueness of solutions for a class of weakly coupled reaction-diffusion systems on evolving spatial domains. Building upon previous works, particularly those of C. Venkataraman \textit{et al.} \cite{Venkataraman2012}, we have extended the global existence results to systems with nonlinearities of polynomial growth, addressing the complexities introduced by time-varying domains. By means of a Lyapunov functional, we have established the global existence and uniqueness of solutions for every isotropic evolution of the domain with a positive scale factor of class $C^{2}$. In addition to mass control, we require one weighted inequality at a weight meeting the explicit threshold in (\ref{Cond_lambda}). If both mass control constants vanish, the $L^p$ estimate (\ref{Lp_decay}) implies decay to zero when $\chi(t)\to\infty$. If, instead, the scale factor is bounded above and away from zero and its derivative is bounded, the solutions are uniformly bounded in time. The numerical simulations illustrate the global existence setting of Corollary~\ref{Crollarly3_app}.

\end{document}